\documentclass[11pt,reqno]{amsart}
\usepackage[T1]{fontenc}
\usepackage{lmodern,amssymb,tikz}
\usepackage[letterpaper,textwidth=6.2in,textheight=9.20in,centering]{geometry}
\usepackage[hidelinks]{hyperref}
\newtheoremstyle{cited}{}{}{\itshape}{}{\bfseries}{.}{5pt plus 1pt minus 1pt}
  {\thmname{#1}\thmnumber{ #2}\thmnote{ {\normalfont #3}}}
\theoremstyle{cited}
\newtheorem{theorem}{Theorem}
\theoremstyle{plain}
\newtheorem{lemma}[theorem]{Lemma}
\newtheorem{corollary}[theorem]{Corollary}
\newtheorem{proposition}[theorem]{Proposition}
\theoremstyle{definition}
\newtheorem{example}[theorem]{Example}
\newcommand{\geS}{\succeq_s}
\newcommand{\leS}{\preceq_s}
\newcommand{\gtS}{\succ_s}
\newcommand{\ltS}{\prec_s}
\newcommand{\rv}{^{*}}
\newcommand{\F}[1]{\lfloor #1\rfloor}
\newcommand{\arx}[1]{\href{https://arxiv.org/abs/#1}{arXiv:#1}}
\newcommand{\doititle}[2]{\href{https://doi.org/#1}{\emph{#2}}}
\newcommand{\ord}{\unlhd}
\DeclareMathOperator{\Des}{Des}
\DeclareMathOperator{\dist}{dist}
\definecolor{tealblue}{RGB}{23,84,108}
\definecolor{rust}{RGB}{166,65,28}
\newcommand{\norm}[1]{\lVert #1\rVert}
\newcommand{\low}{\mathcal{L}}
\title[Schur-maximal ribbons and descent classes]{Schur-maximal connected skew shapes\\ and two-sided descent classes}
\author[S. C. C. Sun]{Sophie C. C. Sun}
\address{Department of Mathematics, Tianjin University of Finance and Economics, Tianjin 300222, P.R. China}
\email{sophiesun@tjufe.edu.cn}
\author[Y. Zhao]{Yongkang Zhao}
\address{College of Computer Science and Technology, Civil Aviation University of China, Tianjin 300300, P.R. China}
\email{ykzhao@cauc.edu.cn}
\hypersetup{pdftitle={Schur-maximal connected skew shapes and two-sided descent classes},pdfauthor={Sophie C. C. Sun and Yongkang Zhao}}
\date{}
\begin{document}
\begin{abstract}
We show that the diagonal ribbon of a rectangle maximizes each
Schur coefficient among connected skew shapes of fixed size and
height, as conjectured by McNamara and Pylyavskyy. The only shapes
with the maximizing skew Schur function are the diagonal ribbon
and its rotation through $180^\circ$. Our main tool is a block
reversal inequality for ribbon Schur functions. It also identifies the
greatest ribbon in the Schur-positivity order when the rows have two
prescribed lengths of given multiplicities. The resulting
comparisons, together with estimates for squared Hall norms, settle
Gessel's conjecture on the largest class of permutations with given
descent and inverse descent sets. We determine all maximizing pairs.
\end{abstract}
\maketitle

\section{Introduction}
For symmetric functions $f$ and $g$, write $f\leS g$ when $g-f$
has nonnegative Schur coefficients, and $f\ltS g$ if in addition
$f\ne g$. A ribbon is an edge-connected skew diagram containing
no $2\times2$ square. Throughout, we identify translates and count
only nonempty rows and columns. Let $[A]$ denote the equivalence
class of a skew diagram $A$ under equality of skew Schur functions;
we set $[A]\leS[B]$ if $s_A\leS s_B$.

A ribbon is equitable if its row lengths differ by at most one and
likewise for its column lengths. Although equitable ribbons of the same size and height have identical
Schur support \cite[Theorem~1.5]{MV}, their nonzero coefficients need
not agree. McNamara and Pylyavskyy conjectured that a particular
ribbon maximizes all these coefficients. McNamara and van Willigenburg verified
the conjecture through size $33$ \cite[Introduction and Remark~3.10]{MV}.
McNamara's 2015 lecture dates the conjecture to 2007 and reports
evidence through size $34$ \cite[Conjecture~2]{McNtalk}.
Tom and van Willigenburg proved the conjecture when the equitable
ribbon classes form a chain, and also for ribbons with exactly two
short rows \cite[Theorem~35, Remark~36, Corollary~53 and Remark~54]{TV}.
They further showed that the diagonal ribbon is maximal when the
same number of short rows occurs in each gap between long rows and
at each end \cite[Corollary~80 and Remark~81]{TV}.

Fix $1\le n\le N$ and set $c=N-n+1$. The ribbon in the conjecture
is obtained by taking the cells of an $n\times c$ rectangle whose
interiors meet the rising diagonal, together with the cell
immediately southeast of each interior lattice point on the
diagonal. We write $D_{n,c}$ for this ribbon; see
Figure~\ref{fig:grid}.

\begin{theorem}[{\cite[Conjecture~1.3]{MV}}]\label{thm:main}
For $1\le n\le N$, every connected skew diagram $A$ of size $N$
with $n$ rows satisfies
\[
                   s_A\leS s_{D_{n,N-n+1}} .
\]
Equality holds precisely for the indicated ribbon and its $180^\circ$
rotation. The $N$ classes $[D_{n,N-n+1}]$ are exactly the maximal
elements in the subposet of connected diagrams of size $N$.
\end{theorem}

\begin{figure}[t]
\centering
\begin{tikzpicture}[x=.33cm,y=.33cm,font=\small]
\foreach \x/\n/\c/\labeltext in {0/5/8/{2,3,2,3,2},17/6/9/{2,3,2,3,2,2}}{
 \begin{scope}[shift={(\x,0)}]
 \foreach \i in {1,...,\n}{
  \pgfmathtruncatemacro{\lft}{floor((\i-1)*\c/\n)}
  \pgfmathtruncatemacro{\rgt}{ceil(\i*\c/\n)}
  \fill[tealblue!19] (\lft,\i-1) rectangle (\rgt,\i);
  \pgfmathtruncatemacro{\hit}{mod(\i*\c,\n)}
  \ifnum\hit=0\relax\ifnum\i<\n\relax
   \fill[rust!50] (\rgt,\i-1) rectangle (\rgt+1,\i);
   \draw[rust,thick] (\rgt+.25,\i-.5)--(\rgt+.75,\i-.5);
  \fi\fi
 }
 \draw[step=.33cm,black!55,thin] (0,0) grid (\c,\n);
 \draw[tealblue,very thick] (0,0)--(\c,\n);
 \node[below=3pt] at (\c/2,0) {$D_{\n,\c}\quad(\labeltext)$};
 \end{scope}
}
\end{tikzpicture}
\caption{Rows are read from bottom to top. The two marked cells on
the right account for the internal lattice points.}\label{fig:grid}
\end{figure}

The second conjecture concerns permutations with prescribed
descent and inverse descent sets. For $\pi\in\mathfrak S_N$, write
$\Des(\pi)=\{i:\pi(i)>\pi(i+1)\}$. Given $S,T\subseteq[N-1]$, let
\[
 \beta_N(S,T)=\#\{\pi\in\mathfrak S_N:
                   \Des(\pi)=S,\ \Des(\pi^{-1})=T\}.
\]
Here $[m]=\{1,\ldots,m\}$, with $[0]=\varnothing$.
Write $O$ and $E$ for the odd and the even indices in $[N-1]$.
Stanley \cite[Addendum]{MO} attributes to Gessel the conjecture
that $\beta_N(S,T)$ is maximized at $S=T=O$.
Foulkes studied the enumeration of the doubly
alternating class \cite[\S5]{FoulkesAlt}, for which Stanley gave a
generating function \cite[Theorem~3.1]{Alt}. In a recent preprint,
Jandhyala reports an asymptotic expansion for the count and a
computational verification of the conjecture through $N=22$
\cite[Theorem~1.2 and Remark~4.1]{J}.
We prove the conjectured inequality and determine all maximizing pairs.

\begin{theorem}[{\cite[Problem~131(b)]{ECsupp}}]\label{thm:gessel}
For every $N\ge1$ and $S,T\subseteq[N-1]$,
\[
                    \beta_N(S,T)\le\beta_N(O,O).
\]
For even $N\ge4$ the maximizing pairs are $(O,O)$ and $(E,E)$.
For odd $N\ge5$ they are all four pairs in $\{O,E\}^2$.
For $N\le3$ the maximum is one, attained exactly when $|S|=|T|$.
\end{theorem}

It is useful to allow two row lengths that are not necessarily
consecutive. For a composition $U$, let $r_U$ be the Schur function
of the ribbon whose row lengths, read from bottom to top, are the
parts of $U$. For integers $1\le a<b$
and a binary word $w$, let $\alpha(w)$ be the composition obtained
by replacing each $0$ by $a$ and each $1$ by $b$. For $0\le k<n$,
define $d=d(n,k)$ by
\begin{equation}\label{eq:target}
 \sum_{j=1}^{i}d_j=\left\lfloor\frac{(k+1)i}{n}\right\rfloor
        \quad(0\le i<n),\qquad d_n=0 .
\end{equation}
Since the right-hand side increases by zero or one for $i<n$ and
equals $k$ at $i=n-1$, the word $d$ has exactly $k$ ones.
We denote the reversal of $U$ by $U\rv$; on ribbons this is a
half-turn. For instance, $d(6,2)=010100$. With $a=2$ and $b=3$
the row lengths are $(2,3,2,3,2,2)$, as in the right-hand diagram
of Figure~\ref{fig:grid}.

\begin{theorem}\label{thm:two}
For $1\le a<b$ and every binary word $w$ of length $n$ with $k<n$ ones,
\[
           r_{\alpha(w)}\leS r_{\alpha(d(n,k))}.
\]
Equality holds exactly when $w=d(n,k)$ or $w=d(n,k)\rv$.
\end{theorem}

For $b=a+1$, this implies Tom and van Willigenburg's conjecture for
equitable ribbons \cite[Conjecture~12]{TV}. The case $(a,b)=(1,2)$
also covers nonequitable ribbons such as $(2,1,1,2)$, with column lengths $(1,4,1)$.

\begin{proof}[Deduction of Theorem~\ref{thm:main} from Theorem~\ref{thm:two}]
If $A$ is not a ribbon, horizontal row shifts give a strictly greater
ribbon with the same row lengths \cite[Proposition~3.3]{MV}.
If two lengths differ by more than one, \cite[Proposition~3.5(a)]{MV}
gives a strictly greater, row-equitable ribbon via the balancing
identities of King, Welsh and van Willigenburg
\cite[Corollary~2.8 and Theorem~2.13]{KWV}. This step preserves
height since ribbons of the same size and different heights are
incomparable \cite[Lemma~3.8]{MV}.

Write $N=an+k$, where $0\le k<n$. The resulting ribbon has $n-k$
rows of length $a$ and $k$ of length $a+1$. The $i$th row from the
bottom in $D_{n,c}$ begins in column $\F{(i-1)c/n}+1$ and ends in
column $\F{ic/n}+1-\mathbf{1}_{i=n}$. Indeed, the extra cell at an
interior lattice point belongs to the row immediately below the point.
Consecutive rows therefore overlap in one column. The first $i<n$
row lengths sum to $i+\F{ic/n}=ai+\F{(k+1)i/n}$, and all $n$ sum
to $N$. Hence the row sequence is $\alpha(d(n,k))$ with $b=a+1$.

Theorem~\ref{thm:two} gives the desired inequality. Both reductions
are strict whenever needed, so equality holds only for $D_{n,c}$
and its half-turn. Every shape equivalent to $D_{n,c}$ is
a ribbon of height $n$ \cite[Lemma~3.2]{MV}. The same description
of its class also follows from \cite[Corollaries~8 and~15]{TV},
since $D_{n,c}$ is equitable.

The $N$ displayed ribbons are incomparable in pairs
\cite[Lemma~3.8]{MV}, and every connected class lies below one
of them. These are therefore precisely the maximal elements.
\end{proof}

McNamara and van Willigenburg suggested encoding the upper boundary
by Christoffel words \cite[\S5.1]{MV}. We encode the row lengths
by a binary word. Adjacent exchanges bring its prefix sums into a
strip around the diagonal. We resolve the choices at interior lattice
points by reversing blocks of rows.

For fixed descent numbers, the Schur comparisons determine a maximizing
pair of descent sets (Section~\ref{sec:descent}). To optimize over the
descent numbers, we compare squared Hall norms of ribbons using a
weighted power-sum expansion and integral estimates
(Sections~\ref{sec:gessel} and~\ref{sec:induct}).

\section{An interlacing criterion for block reversal}\label{sec:reverse}
For compositions $U,V$, denote their concatenation by $UV$ and their
near-concatenation by $U\odot V$ (the two parts meeting at the join
are merged). A positive integer is identified with the corresponding
one-part composition. Let $|U|$ be the sum of the parts and $\ell(U)$
their number. We shall use
\begin{equation}\label{eq:prod}
        r_U=r_{U\rv},\qquad r_Ur_V=r_{UV}+r_{U\odot V}
           \qquad (U,V\ne\varnothing).
\end{equation}
These identities follow from the coarsening formula
\cite[Proposition~2.1 and Equation~(2.2)]{BT}. Both the formula and
the product go back to MacMahon \cite[\S\S168--169]{MacMahon}.
\begin{equation}\label{eq:h}
 r_U=\sum_{W}(-1)^{\ell(U)-\ell(W)}h_{W_1}\cdots h_{W_{\ell(W)}},
\end{equation}
where $h_j$ is the complete homogeneous symmetric function and $W$
ranges over compositions obtained by merging adjacent parts of $U$.

In comparing $P$ and $P\rv$, we read the two exterior words
outwards from the block. Thus we write the full word as $Y\rv PZ$. Let $W(i)$ be the sum of the first $i$ parts of a word
$W$, with $W(0)=0$. For $p=\ell(Y), q=\ell(Z)$ write $Y\ord Z$
if
\begin{equation}\label{eq:tails}
 Y(i)\le Z(i)\quad(0\le i\le\min(p,q)),\qquad
 Y(p)< Z(p)\quad\text{if }p<q.
\end{equation}
Empty words are allowed: $Y\ord\varnothing$ for every $Y$,
whereas $\varnothing\ord Z$ forces $Z=\varnothing$. Prepending
the same word to both sides preserves the relation.

\begin{theorem}\label{thm:reverse}
Let $Y\ord Z$ and $m=\ell(P)\ge1$. Put $A_i=P(i)$ and
$B_i=P\rv(i)$. If
\begin{equation}\label{eq:int}
              B_i\le A_i\le B_{i+1}\qquad(1\le i<m),
\end{equation}
then
\[
  \Delta_{Y,Z}(P):=r_{Y\rv P Z}-r_{Y\rv P\rv Z}\geS0.
\]
Equality holds if and only if $Y=Z$ or $P=P\rv$.
\end{theorem}

The last upper bound in \eqref{eq:int} is automatic, since
$B_m=|P|$. For $P=(v,u)$ with $v>u$, reversal of both full words
recovers the adjacent-row comparison of \cite[Theorem~33]{TV}
with $\delta=Z\rv$, $\gamma=Y$, $a=u$, and $a'=v$.
The present criterion extends that comparison to blocks of arbitrary
length satisfying \eqref{eq:int} and identifies the equality cases.

Theorem~\ref{thm:reverse} can fail if the strict inequality in
\eqref{eq:tails} is replaced by a weak one.
For $Y=(1)$, $Z=(1,1)$ and $P=(2,1)$, all common prefix sums agree,
but the Schur inequality is reversed. Transposing the ribbons and
using \eqref{eq:prod}, we find
\[
 \omega(r_{11211}-r_{12111})=r_{33}-r_{24}
            =h_3^2-h_2h_4=s_{(3,3)}.
\]
Here $\omega$ is the standard involution, which takes the Schur
function of a skew shape to that of its transpose
\cite[Theorem~7.15.6]{EC}. Thus $\Delta_{Y,Z}(P)=-s_{(2,2,2)}$.

King, Welsh and van Willigenburg treated exchanges at the end
of a ribbon \cite[Corollary~2.10]{KWV}. For applications of the
Lam--Postnikov--Pylyavskyy inequality to adjacent exchanges, see
\cite[Remark~3.10]{MV} and \cite[Theorem~33]{TV}.
The next lemma adapts the alignment in the proof of
\cite[Theorem~33]{TV} to allow an additional word $X$ and gives
the equality criterion needed for block reversal.

\begin{lemma}\label{lem:K}
For $Y\ord Z$, integers $v>u\ge1$ and any possibly empty composition
$X$, the difference
\begin{equation}\label{eq:K}
 K_{Y,Z}(v,X,u)= r_{X\rv vY}r_{uZ}-r_{uY}r_{X\rv vZ}
\end{equation}
is Schur-nonnegative. It vanishes exactly when $Y=Z$.
\end{lemma}

\begin{proof}
For skew shapes $A=\lambda/\mu$ and $B=\nu/\rho$, let
$A\vee B=(\lambda\vee\nu)/(\mu\vee\rho)$ and similarly for $\wedge$,
using coordinatewise maximum and minimum. We apply the inequality
of Lam, Postnikov and Pylyavskyy \cite[Theorem~5]{LPP}
\[
                  s_{A\vee B}s_{A\wedge B}\geS s_As_B.
\]
By \eqref{eq:prod} we may read the rows from top to bottom.
Take $A=X\rv vZ$ and $B=uY$.
Align the rows of lengths $v$ and $u$ at their leftmost column $M$,
chosen large enough that all boundary coordinates are nonnegative.
A row occupying columns $L,\ldots,R$ has boundary coordinates
$(R,L-1)$; the coordinates of an empty row coincide.

Put $p=\ell(Y)$ and $q=\ell(Z)$. Insert $\ell(X)$ empty rows above
the aligned row of $B$, each with both coordinates $M+u-1$.
If $X$ is nonempty, the inner coordinate of the preceding row of $A$
is $M+v-2\ge M+u-1$. Hence both coordinates of $A$ are weakly larger
above and at the aligned row. Below it, row $i$ of a tail $W$ has
coordinates
\[
               \big(M+i-1-W(i-1),\ M+i-1-W(i)\big).
\]
In the common tail rows, both coordinates of $B$ are weakly
larger. If $p\ge q$, pad the bottom of $A$ by zeros. If $p<q$, pad
$B$ with empty rows at its last inner coordinate $M+p-1-Y(p)$.
In the latter case $p>0$ by \eqref{eq:tails}; the strict inequality
there gives $M+p-1-Y(p)\ge M+p-Z(p)$, the next outer coordinate of $A$.
The boundary sequences remain weakly decreasing after padding.
The join takes the rows up to and including the aligned row from $A$
and the remaining rows from $B$; the meet takes the complementary
pieces. Hence
$A\vee B=X\rv vY$ and $A\wedge B=uZ$ (Figure~\ref{fig:joinmeet}).

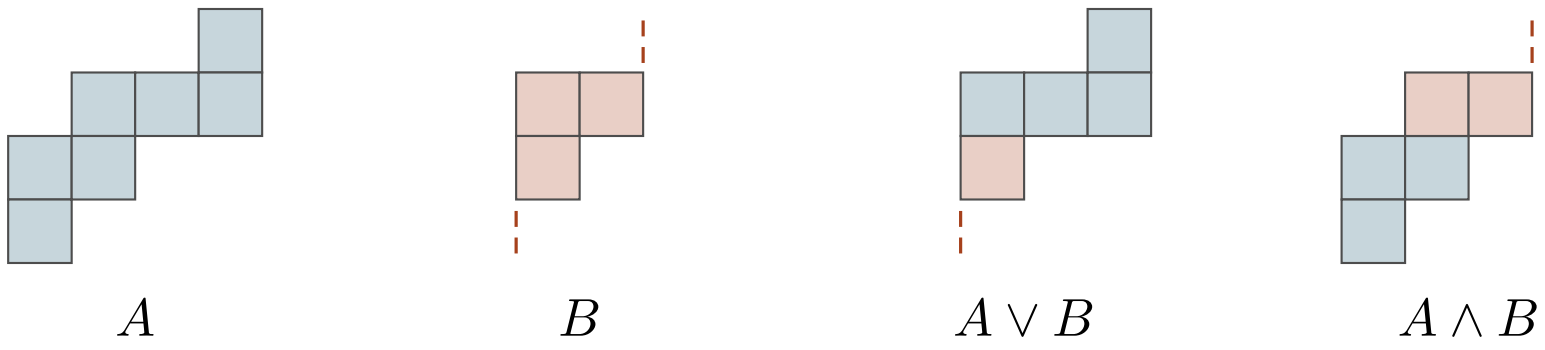
\begin{figure}[htbp]
\centering
\begin{tikzpicture}[x=.42cm,y=.42cm,font=\small]
\begin{scope}
\foreach \i/\j in {4/3,2/2,3/2,4/2,1/1,2/1,1/0}
 {\filldraw[fill=tealblue!24,draw=black!70,thin] (\i,\j) rectangle ++(1,1);}
\node[below=3pt] at (3,0) {$A$};
\end{scope}
\begin{scope}[shift={(7,0)}]
\foreach \i/\j in {2/2,3/2,2/1}
 {\filldraw[fill=rust!25,draw=black!70,thin] (\i,\j) rectangle ++(1,1);}
\foreach \i/\j in {4/3,2/0}
 {\draw[rust,densely dashed,semithick] (\i,\j+.15)--(\i,\j+.85);}
\node[below=3pt] at (3,0) {$B$};
\end{scope}
\begin{scope}[shift={(14,0)}]
\foreach \i/\j in {4/3,2/2,3/2,4/2}
 {\filldraw[fill=tealblue!24,draw=black!70,thin] (\i,\j) rectangle ++(1,1);}
\filldraw[fill=rust!25,draw=black!70,thin] (2,1) rectangle ++(1,1);
\draw[rust,densely dashed,semithick] (2,.15)--(2,.85);
\node[below=3pt] at (3,0) {$A\vee B$};
\end{scope}
\begin{scope}[shift={(21,0)}]
\foreach \i/\j in {1/1,2/1,1/0}
 {\filldraw[fill=tealblue!24,draw=black!70,thin] (\i,\j) rectangle ++(1,1);}
\foreach \i/\j in {2/2,3/2}
 {\filldraw[fill=rust!25,draw=black!70,thin] (\i,\j) rectangle ++(1,1);}
\draw[rust,densely dashed,semithick] (4,3.15)--(4,3.85);
\node[below=3pt] at (3,0) {$A\wedge B$};
\end{scope}
\end{tikzpicture}
\caption{The join and meet in Lemma~\ref{lem:K}, in top-to-bottom
order, for $X=(1)$, $v=3$, $u=2$, $Y=(1)$ and $Z=(2,1)$.
Dashed ticks mark empty rows used for alignment.}\label{fig:joinmeet}
\end{figure}

Chan and Pak's equality criterion \cite[Theorem~3.3]{CP} applies since
$(\lambda\vee\nu)/(\mu\wedge\rho)$ is connected by the overlap in the
aligned row. Since $v>u$, its boundary conditions reduce to
$\nu\subseteq\lambda$ and $\rho\subseteq\mu$, equivalently $Y=Z$ by
the preceding comparisons. For a direct proof, we use the algebraic
independence of the $h_i$. Set $V=X\rv v$ and $U=(u)$,
so $|V|>|U|$, and suppose $K_{Y,Z}(v,X,u)=0$.
If $|Y|\ne |Z|$, the variable $h_{|V|+\max(|Y|,|Z|)}$ appears
in just one of the four factors, with coefficient $\pm1$ by
\eqref{eq:h}; its coefficient in the difference of products cannot
vanish. Write $|Y|=|Z|=s$. Equating coefficients of $h_{|V|+s}$
gives $r_{UY}=\pm r_{UZ}$. Ribbon Schur functions are nonzero and
Schur-nonnegative, so the sign is positive. Cancellation gives
$r_{VY}=r_{VZ}$ as well.

The case $s=0$ is immediate. For positive $s$, note that
$\ell(Y)=\ell(Z)$, since the largest number of $h$-factors in a term
of $r_W$ is $\ell(W)$.
For a nonempty word $W$ define
\[
       f_W(x)=\sum_{i=1}^{\ell(W)-1}x^{W(i)},\qquad
       f(x)=f_Y(x)-f_Z(x).
\]
For $C\in\{U,V\}$, compare the terms with two $h$-factors in
$r_{CY}=r_{CZ}$ under the linear map $h_i h_j\mapsto x^i+x^j$
(with both contributions when $i=j$). In \eqref{eq:h} these terms
retain a single cut and carry the same sign. Cuts within $C$ and
immediately after $C$ contribute equally to both sides, leaving
\[
              x^{|C|}f(x)+x^s f(x^{-1})=0.
\]
Subtract the two identities. Since $|U|\ne|V|$, we get $f=0$.
The word is determined by its proper partial sums and total size,
whence $Y=Z$. Conversely, if $Y=Z$ the products in \eqref{eq:K} coincide.
\end{proof}

\begin{proof}[Proof of Theorem~\ref{thm:reverse}]
If $Y=Z$ or $P=P\rv$, the difference vanishes by \eqref{eq:prod}.
For the remaining cases, induct on $m$. When $m=2$, write $P=vu$
with $v>u$. The near-concatenation terms cancel, leaving
$K_{Y,Z}(v,\varnothing,u)$. There is no nonsymmetric case for $m=1$.

If the first and last parts agree, write $P=vQv$. Then
$\Delta_{Y,Z}(P)=\Delta_{vY,vZ}(Q)$. The two lists of \emph{proper}
partial sums for $Q$ are obtained by dropping the first and last
entries and subtracting $v$ from the others. They still interlace;
also $vY\ord vZ$, $vY\ne vZ$ and $Q\ne Q\rv$. The induction
hypothesis therefore gives $\Delta_{vY,vZ}(Q)\gtS0$.

Otherwise write $P=vUxu$, where $v>u$ and $x$ is the penultimate
part. Merge the last two parts of $P$ and reverse the resulting
word to obtain $Q=(x+u)U\rv v$.
Reverse the factors containing $Y$ and apply
\eqref{eq:prod} to the products in \eqref{eq:K}:
\[
\begin{aligned}
 r_{Y\rv vUx}r_{uZ}
   &=r_{Y\rv PZ}+r_{Y\rv Q\rv Z},\\
 r_{Y\rv u}r_{xU\rv vZ}
   &=r_{Y\rv P\rv Z}+r_{Y\rv QZ}.
\end{aligned}
\]
Subtracting gives
\begin{equation}\label{eq:recur}
   \Delta_{Y,Z}(P)=K_{Y,Z}(v,Ux,u)+\Delta_{Y,Z}(Q).
\end{equation}
The block $Q$ has $m-1$ parts, with proper prefix sums
$B_2,\ldots,B_{m-1}$ and proper suffix sums $A_1,\ldots,A_{m-2}$.
For $1\le i\le m-2$ we have $A_i\le B_{i+1}$, and for
$i<m-2$ we have $B_{i+1}\le A_{i+1}$. Together with
$B_{m-1}<|P|$, these are precisely \eqref{eq:int} for $Q$.
The second term in \eqref{eq:recur} is Schur-nonnegative by induction,
and the first is strictly positive in the Schur order by Lemma~\ref{lem:K}.
\end{proof}

\begin{corollary}\label{lem:pair}
Let $C=C\rv$ be a palindrome, possibly empty, and $1\le a<b$.
For $t\ge1$ put $P_t=(baC)^{t-1}ba$, where powers denote repetition.
If $Y\ord Z$, then $\Delta_{Y,Z}(P_t)\geS0$, strictly when $Y\ne Z$.
\end{corollary}
\begin{proof}
The copies of $C$ in $P_t$ and $P_t\rv$ agree, as do
the partial sums except at the cut after the first letter of each pair.
At this cut $A_i-B_i=b-a$ and $B_{i+1}-B_i=b$, so
$B_i<A_i<B_{i+1}$. Thus \eqref{eq:int} holds.
\end{proof}
\section{Moving the prefix sums into a strip}
Write $r(w)=r_{\alpha(w)}$. In \eqref{eq:tails} we need only
compare the numbers of ones in equal-length prefixes of the binary
words: the corresponding row sums differ by $b-a$ times the
difference of these counts.

If $k=n-1$, write $w=1^p0\,1^q$ and assume $p\le q$ by reversal.
When $p>0$, move the zero one place to the left. In reverse,
the new pair is $10$, with outward words $1^q$ and $1^{p-1}$.
The former is longer and the common prefixes agree; by
Corollary~\ref{lem:pair} the Schur function increases strictly.
Repeated moves take the zero to an end, as in \eqref{eq:target}.
The single-letter case is included.

Assume henceforth that $k+1<n$. Define
\begin{equation*}
 F(i)=\sum_{j=1}^i w_j,\qquad H(i)=(k+1)i-nF(i)\qquad (0\le i\le n).
\end{equation*}
We have $H(0)=0$, $H(n)=n$; the heights of the reversed word
are $H_{\rm rev}(i)=n-H(n-i)$. Say that a word lies
\emph{in the strip} if $0\le H(i)\le n$ at every $i$.
In terms of $F(i)$, this means membership in the integer interval
\[
 I_i=\left[\left\lceil\frac{(k+1)i}{n}\right\rceil-1,\
            \left\lfloor\frac{(k+1)i}{n}\right\rfloor\right]\cap\mathbb Z.
\]

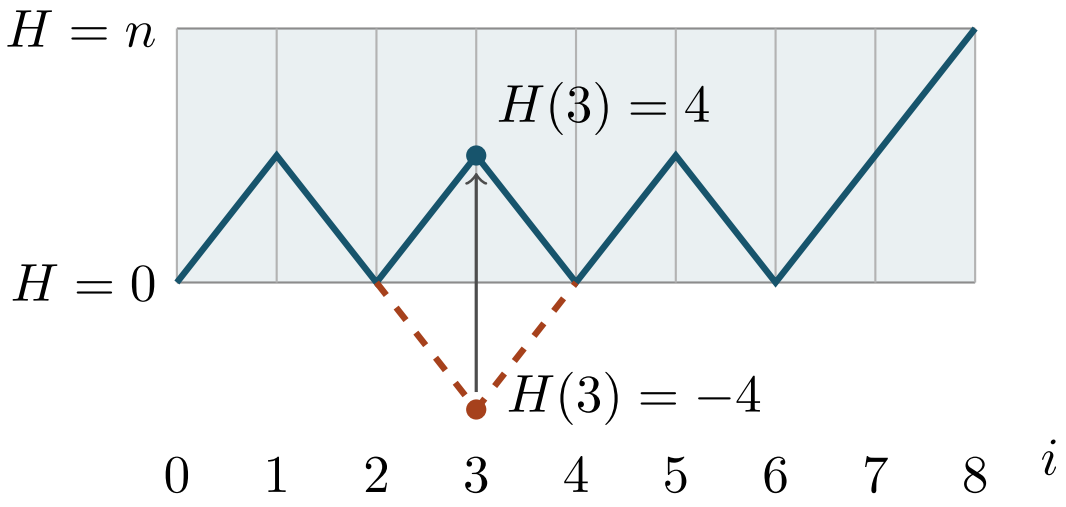
\begin{figure}[htbp]
\centering
\begin{tikzpicture}[x=.66cm,y=.21cm,font=\small]
 \fill[tealblue!9] (0,0) rectangle (8,8);
 \draw[black!45] (0,0)--(8,0) (0,8)--(8,8);
 \foreach \i in {0,...,8} {\draw[black!30,thin] (\i,0)--(\i,8);
   \node[below] at (\i,-4.9) {\i};}
 \node[left] at (0,8) {$H=n$};
 \node[left] at (0,0) {$H=0$};
 \draw[tealblue,very thick] (0,0)--(1,4)--(2,0)--(3,4)--(4,0)--(5,4)--(6,0)--(7,4)--(8,8);
 \draw[rust,dashed,very thick] (2,0)--(3,-4)--(4,0);
 \fill[rust] (3,-4) circle[radius=1.9pt];
 \fill[tealblue] (3,4) circle[radius=1.9pt];
 \draw[->,black!70,semithick] (3,-3.45)--(3,3.45);
 \node[right] at (3.1,-3.65) {$H(3)=-4$};
 \node[above right] at (3,4) {$H(3)=4$};
 \node[right] at (8.45,-5.5) {$i$};
\end{tikzpicture}
\caption{For $n=8$, $k=3$, swapping positions $3,4$ in
$01100100$ gives $01010100$. Only the height at position $3$ changes,
by $n$, bringing the path into the strip.}\label{fig:stripmove}
\end{figure}

\begin{proposition}\label{prop:strip}
The minimum number of adjacent exchanges from $w$ to a word in
the strip is
\[
                 L(w)=\sum_{i=1}^{n-1}\dist(F(i),I_i).
\]
There is a shortest sequence along which $r(w)$ strictly increases
at each step. Its endpoint is the unique nearest word in the strip.
\end{proposition}
\begin{proof}
An exchange of unequal adjacent letters changes only one prefix
sum, and changes it by one. Consequently at least $L(w)$ exchanges
are necessary. Suppose that $w$ lies outside the strip. We shall
find an exchange that decreases $L(w)$ by one and increases the
ribbon Schur function strictly. Each summand
is $\lceil\dist(H(i),[0,n])/n\rceil$; reversal merely reflects
and permutes the heights and hence preserves $L(w)$.
By reversal we may assume $\min H<0$; an exchange found for the
reversed word can be reflected back using \eqref{eq:prod}.
Take the first index $i$ at which the global minimum is attained.
It is an interior index. A one gives a down-step and a zero an
up-step, so $w_iw_{i+1}=10$. Write
$w=S\,10\,T$. For $0\le h\le\min(i-1,n-i-1)$ let $L_h,R_h$ count
ones in the first $h$ letters of $S\rv,T$, respectively. Then
\begin{equation}\label{eq:extreme}
 n(1+L_h-R_h)=H(i-1-h)+H(i+1+h)-2H(i)>0.
\end{equation}
Indeed, $F(i-1-h)=F(i)-1-L_h$ and $F(i+1+h)=F(i)+R_h$.
The inequality is strict because the first height on the right
occurs before the first minimum. Integrality gives $L_h\ge R_h$.
If $i\ge n/2$, take $h=n-i-1$ in \eqref{eq:extreme}.
Its right side is at least $H(n)-H(i)>n$, so $L_h>R_h$.

Exchange $10$ to $01$. In the reverse comparison the new block
is $10$, with outward words $T,S\rv$. The inequalities above
give \eqref{eq:tails}, including its strict condition when $T$ is
shorter. If the two exterior lengths agree, $i=n/2$ and the
strict inequality gives different weights. Corollary~\ref{lem:pair}
with $t=1$ therefore gives a strict increase. This exchange raises
the negative height $H(i)$ by $n$ (Figure~\ref{fig:stripmove}) and leaves
all other heights unchanged. Equivalently, $F(i)$ decreases by
one from above $I_i$, decreasing $L(w)$ by one.
After $L(w)$ such exchanges the word lies in the strip. In any shortest
sequence each prefix count must end at its nearest point in $I_i$;
the endpoint is uniquely determined by those counts.
\end{proof}

\section{Reconciling the choices at lattice points}
The only freedom left after Proposition~\ref{prop:strip} occurs
at the interior indices for which $(k+1)i/n$ is an integer.
At such indices the strip allows two values of $F(i)$; at the
other interior indices it allows only one. Set
\[
      g=\gcd(n,k+1),\qquad L=n/g,\qquad p=(k+1)/g .
\]
Here $0<p<L$ and $p,L$ are coprime. If $i$ is not divisible by
$L$, then $F(i)=\F{ip/L}$. At the interior multiples of $L$
there are two choices,
\begin{equation*}
             F(jL)=jp-e_j,\qquad e_j\in\{0,1\},\quad 1\le j<g .
\end{equation*}

\begin{lemma}\label{lem:form}
Every word in the strip has the form
\begin{equation}\label{eq:form}
            0\,C\,Q_1\,C\,Q_2\,C\,\cdots\,Q_{g-1}\,C\,0 ,
       \qquad
        Q_j=\begin{cases}10 & e_j=0,\\01 & e_j=1.\end{cases}
\end{equation}
The common word $C$ is a palindrome. If $g=1$, this reduces to
$0C0$.
\end{lemma}
\begin{proof}
Since $F(1)=0$ and $F(n-1)=k$, the first and last letters are zero.
The values at $jL-1$ and $jL+1$ are $jp-1$ and $jp$, respectively,
which gives the required pair at positions $jL,jL+1$.
The intervening letters form repeated copies of the word
\[
        C=c_2\cdots c_{L-1},\qquad
        c_i=\F{ip/L}-\F{(i-1)p/L}.
\]
For $1\le i<L$ we have
$\F{(L-i)p/L}=p-1-\F{ip/L}$ by coprimality.
It follows that $c_i=c_{L+1-i}$ for $2\le i<L$.
When $L=2$ the word $C$ is empty.
\end{proof}

In the example $D_{6,9}$ (Figure~\ref{fig:grid}), $g=3$, $L=2$
and $C$ is empty. The two marked cells correspond to choosing
$10$ at both positions. The word $0\,|\,01\,|\,10\,|\,0$ also lies
in the strip; reversing its first pair gives $010100$.

\begin{proof}[Completion of the proof of Theorem~\ref{thm:two}]
Choosing $Q_j=10$ for every $j$ gives $d(n,k)$, whereas choosing
all $Q_j=01$ gives $d(n,k)\rv$ by the symmetry of $C$. With no pairs,
the two words coincide.

Suppose both orientations occur. Let $Q=Q_1$ and let $t$ mark the
end of the initial run, so $Q_1=\cdots=Q_t=Q$ and $Q_{t+1}\ne Q$.
Put $P=Q_1 C Q_2 C\cdots C Q_t$. In $w=SPT$ we have $S\rv=C0$,
and $T$ begins with $C Q_{t+1}$; in particular $T$ is longer than $S$.
Reversing $P$ flips the first $t$ pairs and leaves the intervening
copies of $C$ intact.
\begin{itemize}
\item If $Q=01$, the new block is $(10C)^{t-1}10$. The first
$\ell(S)$ letters of $T$ form $C1$, so $C0$ satisfies
\eqref{eq:tails} against $T$, with strict inequality at the last cut.
\item If $Q=10$, reverse the entire comparison. The new block is
then $(10C)^{t-1}10$, with outward words $T$ and $C0$. Their
prefixes agree up to the end of the second word, which is shorter,
as permitted by \eqref{eq:tails}.
\end{itemize}
The exterior lengths differ in both cases, so the comparison is
strict by Corollary~\ref{lem:pair}. The word retains the form
\eqref{eq:form}; each reversal eliminates exactly one change of
orientation between consecutive pairs. Starting with the word
provided by Proposition~\ref{prop:strip}, repeat until all pairs
have the same orientation. Unless the original word was already
$d(n,k)$ or $d(n,k)\rv$, at least one step was strict. These two
words have the same Schur function by \eqref{eq:prod}.
\end{proof}

\begin{example}\label{ex:34}
McNamara and van Willigenburg \cite[Remark~3.10]{MV} identify the
following comparison as the smallest one left open by their methods.
Here $N=34$, $n=14$, $k=6$, $g=7$, $L=2$, and $C$ is empty.
The rows are
\[
                 2\,|\,32\,|\,32\,|\,23\,|\,32\,|\,23\,|\,23\,|\,2.
\]
The sufficient condition of \cite[Theorem~33]{TV} cannot be applied
to reverse either of the first two pairs from $32$ to $23$: the
left side, read outwards, must dominate the right in prefix sums.
For the first pair this fails at $2<3$, and for the second at
$2+3+2<2+3+3$.

Reverse the first two pairs together to obtain two $23$ pairs
and hence an initial run of three equal pairs. Reversing this
run extends it to four. Successively reversing the inclusive row
intervals $[2,5]$, $[2,7]$, $[2,9]$ gives
\[
 r_{23232233223232}\ltS
 r_{22323233223232}\ltS
 r_{23232323223232}\ltS
 r_{22323232323232}.
\]
The exterior lengths are $(1,9),(1,7),(1,5)$, respectively,
and Corollary~\ref{lem:pair} makes each step strict. The last word is
$\alpha(d(14,6))\rv$.
\end{example}

\section{Two-sided descent classes}\label{sec:descent}
Let $r[S]$ be the Schur function of the ribbon of size $N$ with
proper partial sums $S$. The Hall inner product makes the Schur
functions orthonormal \cite[Corollary~7.12.2]{EC}.
Gessel \cite[Theorem~5]{Gessel} expressed Foulkes's enumeration
\cite[Theorem~6.2]{Foulkes} as the following scalar product.
See also \cite[Corollary~7.23.8]{EC} and \cite[Theorem~2.1]{GZ}.
\begin{equation}\label{eq:Foulkes}
                    \beta_N(S,T)=\langle r[S],r[T]\rangle .
\end{equation}
For $1\le n\le N$ define
\[
    S_n=\left\{\left\lfloor\frac{(N+1)i}{n}\right\rfloor:
                           1\le i<n\right\},\qquad R_n=r[S_n].
\]
By \eqref{eq:target}, $R_n=s_{D_{n,N-n+1}}$.
For example, $N=10$ and $n=4$ give $S_4=\{2,5,8\}$,
with row word $2332$. We return to this ribbon when discussing
border-strip removal.

\begin{corollary}\label{cor:fixed}
If $|S|=n-1$ and $|T|=j-1$, then
\[
        \beta_N(S,T)\le\beta_N(S_n,T)\le\beta_N(S_n,S_j).
\]
In particular, for \emph{every} prescribed inverse descent set $T$,
the class size over $|S|=n-1$ is maximized at the same set $S_n$.
If $j=n$, equality between the first and last terms holds if and
only if both $S,T$ belong to $\{S_n,N-S_n\}$, where $N-S=\{N-i:i\in S\}$.
\end{corollary}
\begin{proof}
Theorem~\ref{thm:main} gives $r[S]\leS R_n$ and $r[T]\leS R_j$.
Since all the Schur coefficients are nonnegative,
\eqref{eq:Foulkes} gives the two inequalities. Suppose $n=j$.
If $r[S]\ne R_n$, then $\langle R_n-r[S],R_n\rangle>0$: every
positive coefficient of $R_n-r[S]$ occurs in the support of $R_n$.
Thus $\langle r[S],r[T]\rangle\le\langle r[S],R_n\rangle<M_n$,
where $M_n=\langle R_n,R_n\rangle$. The same argument applies if
$r[T]\ne R_n$. Equality is therefore possible only if both ribbon functions
equal $R_n$. The stated sets follow from Theorem~\ref{thm:main}
because reversal of a composition reflects its proper partial sums.
\end{proof}

Let $M_n=\langle R_n,R_n\rangle$. With $n=|S|+1$ and $j=|T|+1$,
Corollary~\ref{cor:fixed} and Cauchy--Schwarz give
\[
 \beta_N(S,T)\le\sqrt{M_nM_j},\qquad
 \max_{S,T\subseteq[N-1]}\beta_N(S,T)=\max_{1\le n\le N} M_n .
\]
Take $S=T=S_n$ at a height where $M_n$ is greatest
(see \cite[Problem~131(a)]{ECsupp} for the reduction to $S=T$).
Transposition sends height $n$ to height $N-n+1$ and preserves the
Schur order, since $\omega$ permutes the Schur basis. In particular
it interchanges the greatest classes at these two heights.
Thus $M_n=M_{N-n+1}$, leaving only $\lceil N/2\rceil$ norms
to compare.

\section{The alternating maximum}\label{sec:gessel}
We now compare the norms of the diagonal ribbons. The power-sum
expansion is useful because a part of size at least two can be
removed by applying an adjoint power-sum operator. To keep track
of such parts, assign a factor $t$ to each of them. Differentiation
then counts the possible marked parts, and border-strip removal
expresses the resulting terms in smaller degrees.

\subsection{Reduction to a strict estimate}
Put $M_{\rm alt}=\beta_N(O,O)=\beta_N(E,E)$. Transposition of a ribbon
complements its partial-sum set up to reflection, so
$\omega r[O]=r[E]$. For odd $N$, we have $S_{\lceil N/2\rceil}=E$
and $N-E=O$. For even $N$, we have $S_{N/2}=E$ and $S_{N/2+1}=O$,
and reflection fixes each set. Thus it suffices to show
\begin{equation}\label{eq:goal}
                 M_n<M_{\rm alt}\qquad (n<N/2,\ N\ge4).
\end{equation}
The symmetry $M_n=M_{N-n+1}$ then excludes all noncentral
heights. If the two height indices are equal and central, the
equality cases follow from Corollary~\ref{cor:fixed}.
For distinct central heights, equality in Cauchy--Schwarz would
force $R_{N/2}$ and $R_{N/2+1}$ to be proportional. Since they have equal norms and nonnegative Schur
coefficients, they would have to coincide. But by \eqref{eq:h},
the ordinary polynomial degree of $r_U$ in the independent generators
$h_1,h_2,\ldots$ is $\ell(U)$, and the two ribbons have different heights.
For $N\le3$ every ribbon Schur function is a single Schur function.
The only case besides a row or a column is $r_{21}=r_{12}=s_{21}$
by the Pieri rule \cite[Theorem~7.15.7]{EC}. Thus \eqref{eq:Foulkes}
gives $0$ or $1$ in these degrees, with value $1$ exactly when
$|S|=|T|$.

We use the constants
\[
 \rho=2/\pi,\qquad C=\rho^{-2}<2.468 .
\]
The bound follows from $\pi<355/113$. All terminating decimals
in the proof are exact rational numbers. Write $\low$ for the ribbons $A$
with fewer than $|A|/2$ rows, where $|A|$ is the number of cells.
For $N\ge7$, we will establish the following estimates:
\[
 \frac{C^N}{N!}M_{\rm alt}>1.62,\qquad
 \frac{C^N}{N!}\langle r_A,r_A\rangle<1.60
                    \quad\text{for } A\in\low,\ |A|=N .
\]
When $A$ denotes the ribbon itself, we also write $r_A$.

\subsection{Weighting the nontrivial cycles}
For a homogeneous symmetric function $F$ of degree $m$ with real
coefficients, put $\chi_F(\lambda)=\langle F,p_\lambda\rangle$.
For $\lambda=(1^{a_1}2^{a_2}\cdots)$ set
$z_\lambda=\prod_j j^{a_j}a_j!$ and $q(\lambda)=\sum_{j\ge2}a_j$.
Define
\[
 \Phi_F(t)=\frac{C^m}{m!}
       \sum_{\lambda\vdash m}\frac{\chi_F(\lambda)^2}{z_\lambda}
                 t^{q(\lambda)},\qquad
 U_F=\Phi_F(0),\quad V_F=\Phi_F(1),\quad
 B_F=\left(\int_0^1\Phi_F(t)^2\,dt\right)^{1/2}.
\]
For $F=r_A$, where $A$ is a ribbon of size $m$, we use the subscript
$A$, taking $r_\varnothing=1$. The subscript $\mathrm{alt}$ denotes $r[E]$.
Let $f^A$ denote the number of standard Young tableaux of $A$.
Power-sum orthogonality and the tableau expansion
\cite[Proposition~7.9.3 and Definition~7.10.1]{EC} give
\begin{equation*}
 V_F=\frac{C^m}{m!}\langle F,F\rangle,\qquad
 U_A=\frac{C^m}{(m!)^2}(f^A)^2.
\end{equation*}
The polynomial $\Phi_F$ lies below the chord joining its endpoint
values: indeed, its coefficients are nonnegative and $t^k\le t$
for $k\ge1$ and $0\le t\le1$. Squaring the bound
$(1-t)U_F+tV_F$ and integrating gives
\begin{equation}\label{eq:chord}
 B_F^2\le (U_F^2+U_FV_F+V_F^2)/3 .
\end{equation}

\begin{lemma}\label{lem:weight}
For $0\le t\le1$ and homogeneous $F,G$ we have
$\Phi_{FG}(t)\le\Phi_F(t)\Phi_G(t)$.
If $F$ has degree $N$ and $(N)_s=N!/(N-s)!$, then
\begin{equation}\label{eq:onecycle}
 V_F=U_F+\sum_{s=2}^N\frac{C^s}{s(N)_s}
                     \int_0^1\Phi_{p_s^\perp F}(t)\,dt ,
\end{equation}
where $p_s^\perp$ is adjoint to multiplication by $p_s$.
\end{lemma}
\begin{proof}
Let $F,G$ have degrees $a,d$, and represent the parts of
$\lambda\vdash a+d$ by labeled disjoint blocks of the corresponding
sizes. Given a collection of blocks $I$, let $\lambda_I$ record
their sizes. Expanding in power sums gives
\[
  \chi_{FG}(\lambda)=
 \sum_{I:\,|\lambda_I|=a}
        \chi_F(\lambda_I)\chi_G(\lambda_{I^c}).
\]
For fixed $\mu=\lambda_I$ and $\nu=\lambda_{I^c}$, there are
$z_\lambda/(z_\mu z_\nu)$ choices of $I$. At most
$\binom{a+d}{a}$ collections occur altogether, since their
$a$-element unions are distinct. By Cauchy--Schwarz, the square
of the sum is at most $\binom{a+d}{a}$ times the sum of squares.
Substitute this bound in $\Phi_{FG}$ and group by $(\mu,\nu)$.
The result is $\Phi_F\Phi_G$, since $q(\lambda)=q(\mu)+q(\nu)$ and
\[
 \frac{1}{(a+d)!}\binom{a+d}{a}
 \frac{1}{z_\lambda}\frac{z_\lambda}{z_\mu z_\nu}
 =\frac{1}{a!\,d!\,z_\mu z_\nu}.
\]

For the second identity, a term in the derivative corresponds to
a choice of one of the $a_s$ parts of size $s\ge2$. Deleting the
chosen part leaves a partition $\mu$ of $N-s$ with
$q(\mu)=q(\lambda)-1$.
The identities $a_s/z_\lambda=1/(s z_\mu)$ and
$\chi_F(\lambda)=\chi_{p_s^\perp F}(\mu)$ give
\[
 \Phi_F'(t)=\sum_{s=2}^N
            \frac{C^s}{s(N)_s}\Phi_{p_s^\perp F}(t).
\]
Integration from $0$ to $1$ gives \eqref{eq:onecycle}.
\end{proof}

\subsection{Removing one strip}
Write $A=(a_1,\ldots,a_n)$, and number its cells along the path
from southwest to northeast. Let $J_i=a_1+\cdots+a_i$, with
$J_0=0$, and put $J=\{J_1,\ldots,J_n\}$. For $2\le s\le N$,
call an interval $(j-s,j]$ of $s$ cells eligible if
\[
             j\in J,\qquad j\ge s,\qquad j-s\notin J .
\]
Let $A_j^-,A_j^+$ be the (possibly empty) ribbon segments
of sizes $j-s$ and $N-j$, respectively, lying before and after
this interval. Set
\[
              W_s(A)=\sum_j\sqrt{B_{A_j^-}B_{A_j^+}},
\]
where the sum is over the eligible endpoints.

\begin{lemma}\label{lem:onebound}
Every ribbon $A$ satisfies
\begin{equation}\label{eq:single}
             V_A\le U_A+
                \sum_{s=2}^N\frac{C^s}{s(N)_s}W_s(A)^2 .
\end{equation}
In applying the bound, one may omit endpoints whose signed
terms in the border-strip rule cancel in groups with zero sum.
Whenever such cancellations are used below, $W_s(A)$ denotes
the sum over the remaining endpoints.
\end{lemma}
\begin{proof}
The border-strip rule follows directly from \eqref{eq:h}.
We use $p_s^\perp h_m=h_{m-s}$, with $h_0=1$ and $h_d=0$ for
$d<0$. As $p_s^\perp=s\,\partial/\partial p_s$ is a derivation,
we may group the terms according to the merged block
$a_\ell+\cdots+a_i$ on which it acts:
\[
 p_s^\perp r_A=
 \sum_{i=1}^n r_{(a_{i+1},\ldots,a_n)}
    \sum_{\ell=1}^i(-1)^{i-\ell}
    r_{(a_1,\ldots,a_{\ell-1})} h_{J_i-J_{\ell-1}-s}.
\]
Fix $i$ and write $u=J_i-s$. The inner sum vanishes if $u<0$,
and equals $(-1)^{i-1}$ if $u=0$. For $u=J_k>0$, coarsening
the prefix by \eqref{eq:h} gives $(-1)^{i-k}r_{(a_1,\ldots,a_k)}$
from the terms with $\ell\le k$; the term with $\ell=k+1$
cancels this contribution. In the remaining case $J_{k-1}<u<J_k$,
the same formula gives
\[
 (-1)^{i-k}r_{(a_1,\ldots,a_{k-1},u-J_{k-1})}.
\]
The terms that survive are precisely those at eligible endpoints
$j=J_i$, so
\[
     p_s^\perp r_A=\sum_j(-1)^{d_j}r_{A_j^-}r_{A_j^+},
\]
where $d_j$ is one less than the number of rows met by the
removed interval.

On each homogeneous component,
$\big(\int_0^1\Phi_F(t)\,dt\big)^{1/2}$ is a weighted Euclidean
norm in power-sum coordinates, with positive weights.
For each product, Lemma~\ref{lem:weight} gives
\[
 \int_0^1\Phi_{r_{A_j^-}r_{A_j^+}}(t)\,dt
 \le \int_0^1\Phi_{A_j^-}(t)\Phi_{A_j^+}(t)\,dt
 \le B_{A_j^-}B_{A_j^+}.
\]
Here the second inequality is Cauchy--Schwarz. The triangle
inequality now bounds the norm of the signed strip sum by
$W_s(A)$. Substituting its square in \eqref{eq:onecycle} proves
\eqref{eq:single}.
\end{proof}

For $A=2332$, the row-end set $J$ is $\{2,5,8,10\}$. The strips of
length two end at $2,5,8$; all are horizontal and contribute
positive terms. The only strip of length three ends at $10$ and
meets two rows. Hence
\[
 p_2^\perp r_{2332}=r_{332}+r_{21}r_{32}+r_{231}r_2,
 \qquad
 p_3^\perp r_{2332}=-r_{232}.
\]
\subsection{Tableaux as integrals}
We use the integral model for a prescribed descent word
\cite[Proposition~2.1]{ELR}.
Encode the horizontal and vertical steps of a ribbon $A$ by $0$
and $1$, respectively. Assign independent uniform labels in
$[0,1]$ to its $N$ cells. Their ranks form a uniform permutation,
so $f^A/N!$ is the probability that the labels increase to the
right and decrease upwards.
On $L^2[0,1]$ let
\[
 (Tf)(x)=\int_0^x f(y)\,dy,\qquad
 (T^*f)(x)=\int_x^1 f(y)\,dy .
\]
By successive conditioning, this probability is obtained by starting
with the constant function $1$, applying $T$ for each $0$ and $T^*$
for each $1$ in path order, and integrating the resulting function.

For $j\ge0$ write $c_j(x)=\sqrt2\cos((j+\tfrac12)\pi x)$ and
$s_j(x)=\sqrt2\sin((j+\tfrac12)\pi x)$. Both families are
orthonormal bases: to see completeness, extend a function on $[0,1]$
to $[0,2]$ by odd reflection about $1$ for the cosine expansion,
and even reflection for the sine expansion. Only odd frequencies
occur in either expansion. Integrating gives
\[
 Tc_j=\rho_j s_j,\qquad T^*s_j=\rho_j c_j,
 \qquad \rho_j=\rho/(2j+1).
\]
Thus $\norm{T}=\norm{T^*}=\rho$. For $N\ge2$, the alternating ribbon
with partial sums $E$ begins with a $0$ step. The classical Euler number
expansion \cite[Corollary~4.2]{ELR} then yields the lower bound
\[
 \frac{f^{\rm alt}}{N!}=
 2\sum_{j\ge0}(-1)^{j(N+1)}\rho_j^{N+1}
 \ \ge\ 2\rho^{N+1}\big(1-3^{-(N+1)}\big).
\]
The cosine and sine vectors have integrals
$(-1)^j\sqrt2\,\rho_j$ and $\sqrt2\,\rho_j$, respectively.
For even $N$, use the first two terms of the alternating series;
for odd $N$, the first term alone suffices. Thus for $N\ge7$
\begin{equation}\label{eq:altlow}
 V_{\rm alt}\ge U_{\rm alt}\ge (4/C)(1-3^{-8})^2>1.62.
\end{equation}
For the last inequality, $4/C>1000/617$ and
$(1-3^{-8})^2>1-1/3000$.

For a general ribbon, use the operator norm $\rho$ for all but
the first and last steps. Move the operator for the last step
across the inner product and note that
$\norm{T1}=\norm{T^*1}=1/\sqrt3$. The two end factors together
contribute at most $1/3$, giving
\begin{equation}\label{eq:basicu}
            U_A\le C^3/9<1.68 \qquad (N\ge3).
\end{equation}
A pair $00$ contributes at most $1/\sqrt{12}$ in operator norm,
since the kernel $(x-y)_+$ of $T^2$ has squared integral $1/12$.
At an endpoint we instead use
$\norm{T^2 1}=\norm{(T^*)^2 1}=1/\sqrt{20}$. For $A\in\low$,
there are at least two more zeros than ones, so the word contains
$00$. Considering an interior pair and an endpoint pair separately,
we obtain, for $N\ge4$,
\begin{equation}\label{eq:shortu}
              U_A\le\max\{C^5/108,C^4/60\}<0.86 .
\end{equation}

If the step word contains $1001$ with at least one step on each
side, there is a sharper bound than \eqref{eq:shortu}. The operator
$T^*T^2T^*$ has kernel
\[
 K(x,z)=\int_x^1\int_0^{\min(y,z)}(y-u)\,du\,dy
 =\begin{cases}
 \dfrac{z(1-x^2)-z^2(1-x)}2,&z\le x,\\[4pt]
 \dfrac{z-z^2}2+\dfrac{z^3-x^3}6,&x\le z.
 \end{cases}
\]
Integrating over the two triangles of the unit square gives
\[
 \norm{T^*T^2T^*}^2
 \le \int_0^1\int_0^1K(x,z)^2\,dz\,dx
 =\frac{37}{20160}+\frac3{320}=\frac{113}{10080}.
\]
Using \eqref{eq:basicu} for the two end factors and $\rho$ for each
of the $N-7$ other steps, we obtain
\begin{equation}\label{eq:isolate}
            U_A\le \frac{113 C^7}{90720}<0.70,
\end{equation}
where the last inequality follows from $C<2.47$.

\section{Induction on the size}\label{sec:induct}
In view of \eqref{eq:altlow}, an upper bound of $1.60$ for $V_A$
at heights below $N/2$ suffices when $N\ge7$. We include a bound
for the integral norm $B_A$ to close the induction.
The initial cases $4\le N\le6$ will be checked separately.

\begin{proposition}\label{prop:induction}
For every ribbon $A$ of size $N$,
\begin{equation}\label{eq:allB}
 B_A\le2.5.
\end{equation}
If $N\ge4$ and $A$ has fewer than $N/2$ rows, then
\begin{equation}\label{eq:smallB}
 V_A<1.60,\qquad B_A\le1.28.
\end{equation}
\end{proposition}

We argue by strong induction on $N$, with $B_\varnothing=1$.
All the $B$-terms on the right-hand side of \eqref{eq:single}
come from smaller ribbons. Since $V_A$ is proportional to the sum
of the squares of the Schur coefficients, Theorem~\ref{thm:main}
gives $V_A\le V_{D_{n,N-n+1}}$ for every ribbon $A$ of height $n$.
Transposition preserves $V_A$ and interchanges heights $n$ and $N-n+1$.

For $N\ge4$, it therefore suffices to prove $V_A<1.60$ for diagonal
ribbons of height $n<N/2$ and $V_A<3.15$ for the alternating ribbon.
The first bound then holds for every $A\in\low$ of size $N$, and
the second for every ribbon of size $N$. We bound $U_A$ for each
such ribbon directly by \eqref{eq:shortu} or \eqref{eq:basicu}.
The chord bound \eqref{eq:chord} now gives the required estimates
for $B_A$, since
\[
 \frac{.86^2+.86(1.60)+1.60^2}{3}<1.28^2,\qquad
 \frac{1.68^2+1.68(3.15)+3.15^2}{3}<2.5^2.
\]

\subsection{Initial values and the first three heights}\label{sec:initial}
For $1\le N\le6$, the alternating squared norms $M_{\rm alt}$ are
$1,1,1,2,3,8$. The first three are immediate. For the others,
\eqref{eq:prod} and the Pieri rule \cite[Theorem~7.15.7]{EC} give
(in string notation for partitions)
\[
 \begin{split}
 r_{22}&=s_{31}+s_{22},\\
 r_{221}&=r_{22}h_1-r_{23}=s_{32}+s_{311}+s_{221},\\
 r_{222}&=r_{22}h_2-r_{24}
         =s_{42}+s_{33}+s_{411}+2s_{321}+s_{222}.
 \end{split}
\]
At height one the squared norm is $1$. At height two the maximum is $\lfloor N/2\rfloor$, since $r_{uv}=h_uh_v-h_{u+v}$
has $\min(u,v)$ distinct Schur terms, all with coefficient one.
This settles \eqref{eq:goal} in degrees $4,5,6$; for $N\le6$ all
squared norms are bounded by the corresponding alternating value.
In particular, $V_A<3.15$ in these degrees. For $3\le N\le6$,
\eqref{eq:basicu} and \eqref{eq:chord} then give $B_A\le2.5$.
We record the bounds needed later, using $C<2.47$.
\[
\begin{array}{c|ccccc}
 N&1&2&3&4&6\\ \hline
 \text{upper bound for }U_A&C&C^2/4&C^3/9&25C^4/576&C^3/9\\
 \text{upper bound for }V_A&C&C^2/2&C^3/6&2C^4/24&8C^6/720\\
 \text{upper bound for }B_A&2.5&2.34&2.12&2.40&2.12
\end{array}
\]
When $N=4$, the expansion gives
$\langle r_{22},p_1^4\rangle=3+2=5$, an upper bound at heights two
and three by domination and transposition. The two other heights
each have one tableau. The last column, for example, follows by
substituting $C^3/9$ and $C^6/90$ into \eqref{eq:chord}.

For $n=1$ we have $V_A=C^N/N!$, which is below $1.60$ at $N=4$
and decreases thereafter. If $n=2$ and $A\in\low$, then $N\ge5$
and \(V_A\le C^N\lfloor N/2\rfloor/N!\). At $N=5$ the upper bound
is already below $1.60$; it decreases with $N$ since the floor
factor increases by a factor of at most $2$ and $(N+1)/C>2$.

At height three, let $\alpha$ be the diagonal composition and put
$h_\alpha=\prod_i h_{\alpha_i}$. Repeated application of
\eqref{eq:prod} yields $r_\alpha\leS h_\alpha$; hence
\[
 M_3\le\langle h_\alpha,r_\alpha\rangle
       \le\langle h_\alpha,h_\alpha\rangle .
\]
The scalar product $\langle h_\alpha,h_\gamma\rangle$ counts nonnegative
integer matrices with row sums $\alpha$ and column sums $\gamma$
\cite[Corollary~7.12.3]{EC}. For $N\ge9$, the first two rows determine
the third and admit at most $\binom{\lceil N/3\rceil+2}{2}^2$ choices.
At $N=9$ this is $100<1.60\cdot 9!/C^9$. With each increase of $N$,
the bound grows by a factor of at most $9/4$, less than $(N+1)/C$.

For $N=8$, both margins are $(3,3,2)$. There are $6\cdot10$ ways
to fill the row of sum $2$ and one fixed row of sum $3$.
If the row of sum $2$ contributes $0$, $1$ or $2$ to the column of
sum $2$, then $3\cdot1$, $2\cdot3$ or $1\cdot6$ choices, respectively,
exceed that column sum.
Discarding these $15$ choices gives
$M_3\le45<1.60\cdot 8!/C^8$.

For $N=7$, consider the two rows of sum $2$. Of the $36$ possible
choices, five violate the bound in each column of sum $2$, and one
violates the bound in the column of sum $3$. The five choices arise
from entry pairs $(1,2),(2,1),(2,2)$ in the given column, with
multiplicities $2,2,1$. Since the two rows contain only four units
in all, the violations are disjoint. The remaining choices give $\langle h_{232},h_{232}\rangle=25$. The corresponding
two-column count $\langle h_{232},h_5h_2\rangle$ is $6$, since
two units can be distributed among the three rows in six ways.
Now $r_{232}=h_{232}-2h_5h_2+h_7$ by \eqref{eq:h}, so
$M_3\le\langle h_{232},r_{232}\rangle=25-2\cdot6+1<1.60\cdot 7!/C^7$.
This proves \eqref{eq:smallB} at these heights.

\subsection{Strips of length at least four}
Assume now that $N\ge7$ and that the bounds hold in smaller degrees.
In \eqref{eq:single}, it suffices to consider diagonal ribbons of
height $n\le\lceil N/2\rceil$. All their rows have length at least
two, except in odd degree for the alternating ribbon, whose row
word is $2^{(N-1)/2}1$, with the exponent denoting repetition.

For this ribbon $p_s^\perp r_A=0$ when $s=2h$ with $2\le s<N$.
The only possible endpoints, $s$ and $N$, leave the same ribbon
$2^{(N-1)/2-h}1$ with opposite signs $(-1)^{h-1}$ and $(-1)^h$.
This also follows from Foulkes's character formula
\cite[Theorem~6.1]{FoulkesAlt} (see \cite[Theorem~2.2(a)]{Alt}).
For odd $s<N$, only even endpoints occur. In particular, the
surviving endpoints for a fixed $s$ are at least two apart.
We obtain
\begin{equation}\label{eq:spacing}
                 W_s\le \tfrac54(N-s+1).
\end{equation}
Put $u=N-s$. The left segment sizes lie in $[0,u]$, and induction
bounds each summand by $2.5$. This gives \eqref{eq:spacing} if
at most $(u+1)/2$ sizes occur. Otherwise $u$ is even and the
sizes are $0,2,\ldots,u$. For $u>0$, one segment is empty at
each extreme, so those two terms are at most $\sqrt{2.5}$ each.
The saving $2(2.5-\sqrt{2.5})>1.25$ gives \eqref{eq:spacing}.
When $u=0$, the sum is at most $1$.

Write $c_0=2.47>C$. The contribution in \eqref{eq:single} from
$s\ge4$ is bounded by
\[
 T_N=\frac{25}{16}\sum_{s=4}^N
        \frac{(N-s+1)^2 c_0^s}{s(N)_s}.
\]
Let $t_{N,s}$ be the summand including the factor $25/16$.
For fixed $s$ and $u=N-s$,
\[
 \frac{t_{N+1,s}}{t_{N,s}}
       =\frac{(u+2)^2}{(u+1)(u+s+1)}<1.
\]
The last summand for $N$ exceeds the last two for $N+1$, since
\[
 \frac{t_{N+1,N}+t_{N+1,N+1}}{t_{N,N}}
         =\frac4{N+1}+\frac{c_0N}{(N+1)^2}<1\qquad(N\ge7).
\]
Hence $T_N$ decreases for $N\ge7$.

With $c_0=2.47$, rounding each summand of $T_N$ upward to four
decimal places before summing gives the rational bounds
\begin{equation}\label{eq:tail}
 T_7<.4516<.47,\qquad T_9<.2474<.25,\qquad T_{11}<.1525<.16.
\end{equation}

It remains to bound the contributions from strips of sizes two
and three. In \eqref{eq:single}, the estimate above gives
\begin{equation}\label{eq:budget}
       V_A\le U_A+\frac{3.06W_2^2}{N(N-1)}
                  +\frac{5.03W_3^2}{N(N-1)(N-2)}+T_N .
\end{equation}

\subsection{Central heights}
For the alternating ribbon in odd degree, $W_2=0$. In even degree
only the first domino is removable, so $W_2^2\le2.5$.
By \eqref{eq:basicu}, \eqref{eq:spacing} and \eqref{eq:budget},
\[
 V_{\rm alt}\le1.68+
 \frac{7.65\,\mathbf1_{2\mid N}}{N(N-1)}
 +\frac{7.86(N-2)}{N(N-1)}+0.47 <3.15 .
\]
On each parity the two fractions decrease for $N\ge7$. Their sum
is below $1$ at $N=7$ and below $.14+.85$ at $N=8$. By
Theorem~\ref{thm:main} and transposition, the same bound on $V_A$
holds at both central heights, proving \eqref{eq:allB} there.

\subsection{The remaining heights}
Let $A$ be the diagonal ribbon with $4\le n<N/2$.
A term in $W_2$ is at most $1.28$ when both segments belong to
$\low$ and have size at least four. If only one is such a segment,
the bound is $\sqrt{1.28\cdot2.5}<1.79$; if the other is empty,
it is $\sqrt{1.28}<1.14$.

\smallskip
\noindent\emph{Rows of lengths two and three, with both ends short.}
First suppose $N=2n+k$ with $1\le k\le n-2$.
The first and last rows have length two by \eqref{eq:target}.
A domino may end at the first row or any of the $k$ rows of
length three. The former removal leaves a ribbon in $\low$ of
size $N-2$. Suppose the $t$th row of length three is row $i$.
The two segments then have $i$ and $n-i$ rows; their sizes minus
twice the corresponding row counts are $t-2$ and $k-t$,
respectively. The left segment belongs to $\low$ precisely if
$t\ge3$, and the right segment precisely if $t<k$. A segment
in $\low$ here has at least four cells. When $k\ge3$, the choices
$t=1,2,k$ give just one such segment; the others give two. Thus
\begin{equation*}
 W_2\le
 \begin{cases}
 1.14+2.5=3.64,& k=1,\\
 1.14+1.79+2.5=5.43,& k=2,\\
 1.14+3(1.79)+(k-3)1.28=1.28k+2.67,& k\ge3 .
 \end{cases}
\end{equation*}
A strip of size three ends at a row of length two other than the
first, and also contains the final cell of the preceding row. Hence $W_3\le2.5(n-k-1)\le1.25(N-5)$.

For $k=1$ the unique row of length three gives a factor $1001$
with steps on both sides, so $U_A<0.70$ by \eqref{eq:isolate}.
For $k\ge2$, take the endpoint bound of \eqref{eq:basicu}
and group the two horizontal steps in each row of length three.
In the squared norm estimate, each group replaces $\rho^4$ by
$1/12$. We have
\[
 U_A\le(C^3/9)(C^2/12)^k
       <\begin{cases}0.44,&k=2,\\0.23,&k\ge3.\end{cases}
\]

For $N\ge11$ the term with $W_3$ is below $0.315$, since
$25(N-5)^2\le N(N-1)(N-2)$. The difference between the two sides, right minus left, is
$(x^3-x)+5x^2+90>0$ for the nonnegative integer $x=N-11$.
For $k=1,2$ we use $N\ge11,12$, respectively. If $k\ge3$,
then $N\ge3k+4$ and
\[
 \frac{(1.28k+2.67)^2}{(3k+4)(3k+3)}
 \le \frac{6.51^2}{13\cdot12},
\]
since both linear ratios decrease. Therefore \eqref{eq:budget} gives
\[
 V_A<0.315+0.16+
 \max\left\{
 0.70+\frac{3.06(3.64)^2}{11\cdot10},\
 0.44+\frac{3.06(5.43)^2}{12\cdot11},\
 0.23+\frac{3.06(6.51)^2}{13\cdot12}
 \right\}<1.60 .
\]

The preceding estimates leave two cases, $n=4$ and $N=9,10$.
The table lists the two segments for each eligible endpoint of
$2322$ and $2332$; the latter was computed after
Lemma~\ref{lem:onebound}.
\[
\begin{array}{c|l|l}
 A & s=2 & s=3\\ \hline
 2322 &(\varnothing,322),(21,22)&(22,2),(231,\varnothing)\\
 2332 &(\varnothing,332),(21,32),(231,2)&(232,\varnothing).
\end{array}
\]
The right segments $322,332,32$ belong to $\low$. The initial
bounds in Section~\ref{sec:initial} give contributions at most
$\sqrt{2.40\cdot2.34}$ and $\sqrt{2.12}$ for the two length-three
strips of $2322$, with pairs $(22,2)$ and $(231,\varnothing)$.
Combining these estimates with the induction bounds yields
\[
\begin{array}{lll}
 2322 & W_2\le1.14+\sqrt{2.12\cdot2.40}<3.40,
       & W_3<2.37+1.59=3.96,\\[2pt]
 2332 & W_2\le1.14+\sqrt{2.12\cdot1.28}
               +\sqrt{2.12\cdot2.34}<5.02,
      & W_3\le1.59 .
\end{array}
\]
The estimates \eqref{eq:tail} and \eqref{eq:budget} give
\[
 \begin{split}
 V_{2322}&<0.70+3.06(3.40)^2/72+5.03(3.96)^2/504+0.25<1.60,\\
 V_{2332}&<0.44+3.06(5.02)^2/90+5.03(1.59)^2/720+0.25<1.58 .
 \end{split}
\]

\smallskip
\noindent\emph{All rows of length at least three, except possibly
the last.}
Now $N\ge3n-1$. At equality the row word is $3^{n-1}2$;
otherwise all rows have length at least three. A domino can end
only at a row of length at least three. If it ends at row $i$,
the left segment has $i$ rows and at least $3i-2$ cells, and so
lies in $\low$ if $i\ge3$. The right segment has $n-i$ rows and
at least $3(n-i)-1$ cells, and lies in $\low$ if $i\le n-2$.
Each segment in $\low$ identified in this way has at least four
cells. The contributions to $W_2$ from rows $1,2,n-1$ are thus
at most $1.79$ each, those from rows $3,\ldots,n-2$ at most
$1.28$ each, and that from the final row, when eligible, at most
$1.14$.

If $N=3n-1$, a strip of size three can end only at the first
or last row. If $N\ge3n$, the last row is also eligible for a domino,
and there are at most $n$ endpoints for strips of size three. Thus
\[
 (W_2,W_3)\le
 \begin{cases}
 (1.28n+0.25,\ 5),&N=3n-1,\\
 (1.28n+1.39,\ 2.5n),&N\ge3n,
 \end{cases}
\]
where the inequality is coordinatewise. To estimate $U_A$, group
a pair of steps at the start and in each interior row. At the
end, use a single step if $N=3n-1$ and a pair if $N\ge3n$.
The end factors then have squared norms $1/20$ and $1/3$ in
the first case, and $1/20$ each in the second. Hence
$U_A\le (C^4/60)(C^2/12)^{n-2}<0.17$ in the first case and
$U_A\le (C^5/400)(C^2/12)^{n-2}<0.06$ in the second.

In the denominators of \eqref{eq:budget}, substitute the least
allowed $N$. Both linear ratios in the bound for the domino term
decrease with $n$. The length-three term decreases as well: its
numerator is constant in the first case and proportional to $n^2$
in the second. The bounds at $n=4$ are
\[
 \begin{split}
 0.17+3.06(5.37)^2/110+5.03(5)^2/990+0.16&<1.60,\\
 0.06+3.06(6.51)^2/132+5.03(10)^2/1320+0.16&<1.60 .
 \end{split}
\]
The chord bound \eqref{eq:chord} gives the required estimates
for $B_A$ and closes the induction. Comparing \eqref{eq:smallB}
with \eqref{eq:altlow} proves \eqref{eq:goal} for $N\ge7$;
the smaller degrees are covered by Section~\ref{sec:initial}.
This completes the proof of Theorem~\ref{thm:gessel}.\qed

\clearpage
\section*{Acknowledgements}
This work was supported by the Natural Science Foundation of Tianjin Municipality (Grant No.~25JCQNJC00250) and the National Natural Science Foundation of China (Grant No.~12001398).

\section*{Declaration of AI use}
ChatGPT (OpenAI) helped us check the mathematical arguments for correctness and assisted with manuscript writing. We reviewed its output and take full responsibility for this manuscript.

\end{document}